\documentclass[reqno]{amsart}
\usepackage{amscd}
\usepackage{amssymb}
\usepackage[margin=1in,includeheadfoot]{geometry}
\usepackage{cite}
\usepackage [latin1]{inputenc}

\allowdisplaybreaks[4]

\usepackage{tabularx,booktabs,tikz}
\usepackage{caption}
\usepackage{amsmath}
\usepackage{amsfonts}

\usepackage{amscd}
\usepackage{amsthm}
\usepackage{amssymb} \usepackage{latexsym}

\usepackage{euscript}
\usepackage{epsfig}
\usepackage{graphics}
\usepackage{array}
\usepackage{enumerate}

\usepackage{color}
\usepackage{wasysym}
\usepackage{hyperref}

\def\beq{\begin{equation}}
\def\eeq{\end{equation}}
\def\ba{\begin{array}}
\def\ea{\end{array}}

\newcommand{\x}{{\mathbb x}}

\newtheorem{thm}{Theorem}[section]
\newtheorem{lm}[thm]{Lemma}

\newtheorem{crl}[thm]{Corollary}

\theoremstyle{definition}
\newtheorem{rem}[thm]{Remark}

\theoremstyle{remark}

\begin{document}
\pagestyle{plain}
\title{The structure of positive eternal solutions for spatially inhomogeneous random walks on cylinder graphs}

\author{Lidan Wang}
\email{wanglidan@ujs.edu.cn}
\address{Lidan Wang: School of Mathematical Sciences, Jiangsu University, Zhenjiang 212013, China}

\author{Jingqi Liang}
\email{liangjq2017@sjtu.edu.cn}
\address{Jingqi Liang: Institute of Natural Sciences, Shanghai Jiao Tong University, Shanghai 200240, China}

\thanks{
The corresponding author is Jingqi Liang. The first author is supported by National Natural Science Foundation of China, no.12401135. The second author is supported by Natural Science Foundation of Shanghai, No.24ZR1440700.}

\begin{abstract}
In this paper, we study positive eternal solutions of the discrete heat
equation $\mathcal{L}u=0$ on cylinder graphs
$Q=\Omega\times\mathbb Z$, where $\Omega\subset\mathbb Z^d$ is a
finite connected spatial domain. The operator $\mathcal{L}$ is
associated with a spatially inhomogeneous random walk with bounded
symmetric increments and uniform ellipticity, and zero Dirichlet data
are imposed on the lateral boundary
$\partial Q=\partial\Omega\times\mathbb Z$.

We first prove that the set $U$ of positive eternal solutions is
nonempty and consists of a single positive ray generated by a fixed
positive caloric function. We then establish two-sided exponential
estimates for the temporal behavior of positive eternal solutions,
showing exponential decay as $k\to+\infty$ and exponential growth as
$k\to-\infty$. Finally, we derive the exact separated representation
$u(x,k)=a\rho^k\phi(x)$, where $a>0$ and $(\rho,\phi)$ is the positive
principal eigenpair of the transition matrix associated with the
random walk killed upon exiting $\Omega$. The proofs rely on decay
estimates, global Harnack estimates, and exit-probability estimates
for the killed transition operator.
\end{abstract}

\maketitle\enlargethispage{3pt}



\section{Introduction}

The theory of caloric functions, namely solutions to heat equations, on Euclidean spaces has been extensively developed, with fundamental results concerning uniqueness, structure, and asymptotic behavior \cite{AC, AP, CM5, H9, M}. A classical example is the characterization of positive solutions to the heat equation
$u_t-\Delta u=0$ on the strip $(0,\pi)\times \mathbb{R}$ with zero lateral data: every positive eternal solution is a multiple of $e^{-t}\sin x$. This example illustrates the strong rigidity imposed by positivity and boundary conditions in unbounded cylindrical domains.
Similar classification results have been obtained for more general
second-order parabolic operators with lower-order terms \cite{LW}, in parallel with related theories for elliptic operators in cylindrical
geometries \cite{WWZ, WWZ2}. For continuous parabolic equations,
Harnack inequalities and regularity theory developed by Aronson and
Serrin \cite{AS}, together with heat-kernel and spectral methods
\cite{D1, G1}, provide fundamental tools for studying the long-time
behavior of solutions with Dirichlet boundary conditions.

In the discrete setting, random walks on graphs and their associated harmonic and caloric functions have attracted considerable attention in probability, combinatorics, and analysis \cite{B1, D0, DW, FIM, L0, W}. The study of positive harmonic functions for random walks killed upon exiting a domain is an important topic in discrete potential theory, where killing corresponds to imposing zero Dirichlet boundary conditions. Significant progress has been made for various discrete domains, including general meshes \cite{KT}, orthants \cite{BMS}, globally Lipschitz domains \cite{MS}, isoradial graphs \cite{BR}, and unbounded cylinders \cite{HW}. On the parabolic side, substantial progress has also been made in establishing quantitative estimates for random walks on graphs. Delmotte \cite{D} established parabolic Harnack inequalities and Gaussian heat-kernel bounds for reversible random walks under volume doubling and Poincaré conditions. For spatially inhomogeneous random walks on $\mathbb{Z}^d$, Mustapha \cite{M1} obtained Gaussian estimates, while further work has developed Harnack inequalities and boundary estimates in related settings \cite{MP, EM, M0, BC, GT}.

The heat equation on graphs has also received considerable attention, particularly regarding the rigidity and classification of ancient caloric functions; see, for example, \cite{Ho, HHW, H, HY, WZ}. Hua \cite{H1} established Liouville-type results for ancient caloric functions on graphs with polynomial growth. Lee and Mohandas \cite{Lee2025} studied ancient caloric functions on strip graphs, establishing the nonexistence of nontrivial polynomial-growth ancient solutions and backward uniqueness via parabolic frequency methods. Wang \cite{WL} studied discrete parabolic equations on translation-invariant cylinder graphs, constructing exponential ancient solutions and characterizing the associated spectrum via spectral bands. These works reveal important rigidity and spectral properties of ancient caloric functions on graphs.

For finite spatial domains with time-independent transition probabilities, Perron--Frobenius theory for finite nonnegative matrices provides a natural framework for studying positive eternal solutions \cite{Seneta}. In this paper, we study positive eternal solutions of discrete heat equations on cylinder graphs with a finite connected spatial section, allowing the transition probabilities to depend on the spatial location. We prove that all positive eternal solutions are positive multiples of a fixed positive caloric function. We then establish two-sided exponential estimates for their temporal behavior. Finally, we identify their exact separated form through the positive principal eigenpair of the killed transition operator. Our proofs rely on decay estimates, global Harnack estimates, and properties of the killed transition operator. The results do not require reversibility of the random walk or additional boundary regularity assumptions on the finite spatial domain. We assume symmetric increments at each vertex to work within the framework of existing estimates for spatially inhomogeneous walks; this local symmetry assumption is distinct from reversibility of the Markov chain.

We first recall the setting of random walks on graphs. We consider
a spatially inhomogeneous Markov chain $(S_j)_{j\geq0}$ on
$\mathbb Z^d$ with bounded symmetric increments. More precisely,
let $\Gamma\subset\mathbb Z^d$ be a finite symmetric set, that is,
$\Gamma=-\Gamma$, and let
$\pi:\mathbb Z^d\times\Gamma\to[0,1]$ satisfy
\[
\sum_{e\in\Gamma}\pi(x,e)=1,
\qquad
\pi(x,e)=\pi(x,-e),
\quad x\in\mathbb Z^d,\ e\in\Gamma.
\]
The transition probabilities are given by
\[
\mathbb P[S_{j+1}=x+e\mid S_j=x]
=\pi(x,e),
\quad x\in\mathbb Z^d,\ e\in\Gamma,\ j\geq0.
\]
We assume that $\Gamma$ contains $0$ and all unit vectors in
$\mathbb Z^d$. Moreover, we impose the uniform ellipticity condition
\[
\pi(x,e)\geq\lambda,
\quad x\in\mathbb Z^d,\ e\in\Gamma,
\]
for some constant $\lambda>0$. Since $|\Gamma|\geq 2d+1$, the
normalization and ellipticity conditions imply that
\[
1=\sum_{e\in\Gamma}\pi(x,e)
\geq |\Gamma|\lambda,
\]
and hence
\[
0<\lambda\leq\frac{1}{|\Gamma|}
\leq\frac{1}{2d+1}<1.
\]

The generator associated with this Markov chain is the difference operator
\[
Lu(x):=\sum_{e\in\Gamma}\pi(x,e)
\bigl(u(x+e)-u(x)\bigr),
\qquad u:\mathbb Z^d\to\mathbb R.
\]

Let $A\subset\mathbb Z^d$ be a nonempty finite set connected by
nearest-neighbor steps. We define its outer boundary relative to
$\Gamma$ by
\[
\partial A:=
\{x\in A^c:\ x=z+e
\text{ for some }z\in A,\ e\in\Gamma\},
\]
and write $\overline A:=A\cup\partial A$. A function
$u:\overline A\to\mathbb R$ is said to be harmonic in $A$ if
\[
Lu(x)=\sum_{e\in\Gamma}\pi(x,e)
\bigl(u(x+e)-u(x)\bigr)=0,
\quad x\in A.
\]
Throughout, boundaries of spatial domains are understood relative
to the jump set $\Gamma$.

Let $B=A\times[a,b]\subset\mathbb Z^d\times\mathbb Z$ be a finite
cylinder graph, where $a,b\in\mathbb Z$ and $a<b$. Its lateral boundary
and parabolic boundary are defined by
\[
\partial_l B:=\partial A\times[a,b],
\qquad
\partial_p B:=\partial_l B\cup
(\overline A\times\{a\}).
\]
We write $\overline B:=B\cup\partial_p B$. A function
$u:\overline B\to\mathbb R$ is said to be caloric in $B$ if
\[
\mathcal Lu(x,k):=
\sum_{e\in\Gamma}\pi(x,e)u(x+e,k)-u(x,k+1)=0,
\quad x\in A,\quad a\leq k<b.
\]
Thus, the equation advances the solution from time layer $k$ to
time layer $k+1$. All time intervals in this paper are understood
to be intersected with $\mathbb Z$.

We now consider the cylinder graph
\[
Q:=\Omega\times\mathbb Z,
\]
where $\Omega\subset\mathbb Z^d$ is a nonempty finite connected set
containing $0$. For $E\subset\mathbb Z$, write
\[
Q_E:=\Omega\times E,
\qquad
\partial_l Q_E:=\partial\Omega\times E.
\]
In particular, the lateral boundary of $Q$ is
\[
\partial Q:=\partial_l Q=\partial\Omega\times\mathbb Z.
\]
For $k\in\mathbb Z$, we set
\[
Q_k^+:=\Omega\times\{j\in\mathbb Z:j\geq k\},
\qquad
Q_k^-:=\Omega\times\{j\in\mathbb Z:j\leq k\}.
\]
In particular, we write
\[
Q^+:=Q_0^+,\qquad Q^-:=Q_0^-.
\]

In this paper, we study positive eternal solutions of the discrete
heat equation
\begin{equation}\label{00}
\left\{
\begin{aligned}
\mathcal{L}u(x,k)&=0,
&& (x,k)\in Q,\\
u(x,k)&=0,
&& (x,k)\in\partial Q,\\
u(x,k)&>0,
&& (x,k)\in Q.
\end{aligned}
\right.
\end{equation}
We denote by $U$ the set of positive eternal solutions of \eqref{00}.
For $u\in U$, define
\[
\widehat{u}(k):=\max_{x\in\Omega}u(x,k),
\qquad
m(u):=\inf_{k\in\mathbb Z}\widehat{u}(k).
\]

Our main results concern the classification and temporal behavior of positive eternal solutions on cylinder graphs with finite spatial sections. We first establish the classification theorem below.

\begin{thm}[Classification of positive eternal solutions]
\label{se0}
The set $U$ is nonempty and consists of a single positive ray.
More precisely, there exists a unique $v_0\in U$ satisfying
\[
v_0(0,0)=1
\]
such that
\[
U=\{a v_0:a>0\}.
\]
\end{thm}

The next theorem describes the temporal behavior of positive eternal
solutions through two-sided exponential estimates.

\begin{thm}[Exponential estimates]\label{th2}
There exist positive constants $\alpha,\beta,C,C'$, depending only on
$d,\lambda,\Gamma$ and $\Omega$, such that every $u\in U$ satisfies
\[
\widehat{u}(0)e^{-\alpha k}
\leq \widehat{u}(k)
\leq C\widehat{u}(0)e^{-\beta k},
\qquad k\geq0,
\]
and
\[
C'\widehat{u}(0)e^{\beta|k|}
\leq \widehat{u}(k)
\leq \widehat{u}(0)e^{\alpha|k|},
\qquad k\leq0.
\]
\end{thm}

The preceding theorem provides quantitative bounds on the temporal behavior of positive eternal solutions. We now give a more precise description of their temporal dependence. Using the classification theorem and the Perron--Frobenius theory for finite nonnegative matrices, we obtain the following separated representation and identify the associated principal eigenvalue.

\begin{thm}[Separated form and principal eigenvalue]
\label{exactlaw}
There exist $\rho\in(0,1)$ and a function
$\phi:\overline{\Omega}\to[0,+\infty)$ satisfying
\[
\phi>0\quad\text{in }\Omega,\qquad
\phi=0\quad\text{on }\partial\Omega,\qquad
\phi(0)=1,
\]
such that
\[
U=\bigl\{u_a:a>0\bigr\},
\qquad
u_a(x,k):=a\rho^k\phi(x).
\]
In particular, every $u\in U$ satisfies
\[
\widehat{u}(k)=\rho^k\widehat{u}(0),
\qquad k\in\mathbb Z,
\]
and
\[
m(u)=0.
\]
Moreover, the pair $(\rho,\phi|_\Omega)$ is the positive principal
eigenpair of the transition matrix associated with the random walk
killed upon exiting $\Omega$.
\end{thm}

\begin{rem}
Theorem~\ref{exactlaw} identifies the exact temporal rate, whereas
Theorem~\ref{th2} provides uniform exponential bounds under the
structural assumptions. These results contain different types of
information: the eigenvalue $\rho$ depends on the actual transition
probabilities, while the constants in Theorem~\ref{th2} depend only
on the prescribed parameters and the fixed domain.

The exact representation
\[
\widehat u(k)=\rho^k\widehat u(0)
\]
and the bounds
\[
\lambda\leq\rho\leq(1-\lambda^H)^{1/H}
\]
yield the explicit uniform estimates
\[
\lambda^k\widehat u(0)
\leq
\widehat u(k)
\leq
(1-\lambda^H)^{k/H}\widehat u(0),
\qquad k\geq0,
\]
and
\[
(1-\lambda^H)^{-|k|/H}\widehat u(0)
\leq
\widehat u(k)
\leq
\lambda^{-|k|}\widehat u(0),
\qquad k\leq0.
\]
Here $H$ is the constant defined in Section~2. Equivalently, setting
\[
\alpha_0=-\ln\lambda,
\qquad
\beta_0=-\frac1H\ln(1-\lambda^H),
\]
we obtain
\[
\widehat u(0)e^{-\alpha_0 k}
\leq
\widehat u(k)
\leq
\widehat u(0)e^{-\beta_0 k},
\qquad k\geq0,
\]
and
\[
\widehat u(0)e^{\beta_0|k|}
\leq
\widehat u(k)
\leq
\widehat u(0)e^{\alpha_0|k|},
\qquad k\leq0.
\]
Thus, Theorem~\ref{th2} admits the sharper choice
$\alpha=\alpha_0$, $\beta=\beta_0$, and $C=C'=1$.
The proof of Theorem~\ref{th2}, however, establishes the exponential
bounds directly by block iteration, without using the spectral
representation.
\end{rem}

The proofs rely on decay estimates, global Harnack estimates, and properties of the killed transition operator. Uniform lower bounds on exit probabilities yield temporal decay, while internal paths provide spatial comparison and holding probabilities control the variation between adjacent time layers. The existence of positive eternal solutions is established by normalizing solutions on finite cylinders and passing to a limit, and the classification follows from the global comparison estimates.

The paper is organized as follows. Section 2 establishes the comparison principle and decay estimates. Section 3 proves the global Harnack and comparison estimates for positive caloric functions. Section 4 constructs positive eternal solutions, proves the classification theorem, establishes the two-sided exponential estimates, and finally derives the separated representation and identifies the principal eigenvalue of the killed transition matrix.

\section{Comparison principle and decay estimates}
Let \(\Omega\subset\mathbb Z^d\) be a nonempty finite connected set. We define the killed transition operator \(P\) on the space of functions \(f:\Omega\to\mathbb R\) by
\[
(Pf)(x)=\sum_{\substack{e\in\Gamma\\x+e\in\Omega}}
\pi(x,e)f(x+e),\qquad x\in\Omega.
\]
Since \(\Omega\) is finite, \(P\) can be identified with a finite matrix indexed by \(\Omega\times\Omega\), whose entries are given by
\[
P(x,y)=
\begin{cases}
\pi(x,y-x),& y-x\in\Gamma,\\
0,& y-x\notin\Gamma,
\end{cases}
\qquad x,y\in\Omega.
\]
Equivalently,
\[
(Pf)(x)=\sum_{y\in\Omega}P(x,y)f(y).
\]
Thus, \(P\) is a nonnegative matrix whose row sums are at most one.
If the lateral data vanish, then
\begin{equation}\label{evolutionfull}
\mathcal Lu=0\quad\Longleftrightarrow\quad
u(\cdot,k+1)=Pu(\cdot,k).
\end{equation}

Let
\[
\tau_\Omega=\inf\{j\geq0:S_j\notin\Omega\}.
\]
The powers of $P$ have the probabilistic interpretation
\[
P^j(x,y)=\mathbb P_x[S_j=y,\ \tau_\Omega>j],
\qquad x,y\in\Omega,\quad j\geq0,
\]
where $\mathbb P_x$ denote the
law of the chain started at $x$. Summing over $y\in\Omega$ gives
\begin{equation}\label{survivalfull}
(P^j\mathbf1)(x)=\mathbb P_x[\tau_\Omega>j],
\end{equation}
where $\mathbf1$ denotes the function identically equal to one
on $\Omega$.

For each $x\in\Omega$, define
\[
h(x)=\min\left\{m\geq1:
\begin{array}{l}
\text{there exist }x_0,\ldots,x_m\text{ such that}\\
x_0=x,\quad x_i\in\Omega\ (0\leq i<m),\\
x_m\in\partial\Omega,\quad
x_{i+1}-x_i\in\Gamma\ (0\leq i<m)
\end{array}
\right\}.
\]
Such a path exists because $\Omega$ is finite and connected by
nearest-neighbor steps, and all unit steps are admissible. Define
\begin{equation*}\label{exitlengthfull}
H=\max_{x\in\Omega}h(x)\geq1,
\qquad
\delta=\lambda^H\in(0,1).
\end{equation*}
Thus, $H$ is the maximum, over $x\in\Omega$, of the length of a
shortest admissible path from $x$ to $\partial\Omega$. This
definition also applies when $\Omega$ consists of a single vertex.
Following such a path, the walk exits $\Omega$ within $H$ steps
with probability at least $\lambda^H=\delta$. Consequently,
\[
P^H\mathbf1\leq (1-\delta)\mathbf1.
\]

\begin{lm}[Comparison principle]\label{m1}
Let $u,v:\overline B\to\mathbb R$ satisfy
\[
\left\{
\begin{aligned}
\mathcal Lu(x,k)&\geq \mathcal Lv(x,k),
&&x\in A,\quad a\leq k<b,\\
u(x,k)&\leq v(x,k),
&&(x,k)\in\partial_pB .
\end{aligned}
\right.
\]
Then we have
\[
u\leq v\quad\text{in }\overline B .
\]
\end{lm}

\begin{proof}
Let
$
z=u-v.
$
Then
$
\mathcal L z\geq0,
$
which is equivalent to
\begin{equation}\label{k}
z(x,k+1)
\leq
\sum_{e\in\Gamma}\pi(x,e)z(x+e,k),
\qquad x\in A,\ a\leq k<b .
\end{equation}
Since
$
u\leq v$ on $\partial_pB,
$
we have
\[
z(x,a)\leq0,\qquad x\in A.
\]

We prove by induction that
\[
z(x,k)\leq0,\qquad x\in A,\ a\leq k\leq b .
\]
Assume that for some $k$, $a\leq k<b$,
\[
z(x,k)\leq0,\qquad x\in A .
\]
For each $e\in\Gamma$, either $x+e\in A$ or
$x+e\in\partial A$. If $x+e\in A$, the induction hypothesis gives
\[
z(x+e,k)\leq0.
\]
If $x+e\in\partial A$, then
\[
(x+e,k)\in\partial_lB\subset\partial_pB,
\]
and hence
$
z(x+e,k)\leq0.
$
Therefore, it follows from \eqref{k} that
\[
z(x,k+1)\leq0.
\]
By induction, $z\leq0$ in $A\times[a,b]$. Together with the
boundary condition on $\partial_pB$, this yields
\[
z\leq0\quad\text{in }\overline B.
\]
Consequently, $u\leq v$ in $\overline B$.
\end{proof}

\begin{lm}[Decay lemma]\label{lm-01}
Let $n\in\mathbb Z$ and $M\geq0$. Suppose that
$u:\overline Q_{[n-H,n]}\to\mathbb R$ satisfies
\[
\left\{
\begin{aligned}
\mathcal Lu(x,k)&\geq0,
&&x\in\Omega,\quad n-H\leq k<n,\\
u(x,k)&\leq0,
&&(x,k)\in\partial_lQ_{[n-H,n]},\\
u(x,n-H)&\leq M,
&&x\in\Omega.
\end{aligned}
\right.
\]
Then we have
\[
\widehat u(n)\leq(1-\delta)M,
\]
where $\delta$ depends only on $\lambda,\Gamma$ and $\Omega$.
\end{lm}

\begin{proof}
Let $w$ be the caloric function in
$Q_{[n-H,n]}$ with zero lateral boundary data and constant initial
value $M$, namely
\[
\left\{
\begin{aligned}
\mathcal Lw(x,k)&=0,
&&x\in\Omega,\quad n-H\leq k<n,\\
w(x,k)&=0,
&&(x,k)\in\partial_lQ_{[n-H,n]},\\
w(x,n-H)&=M,
&&x\in\Omega.
\end{aligned}
\right.
\]
Since $\mathcal Lu\geq\mathcal Lw$ and
$u\leq w$ on $\partial_pQ_{[n-H,n]}$,  it follows from Lemma \ref{m1} that \[
u\leq w\quad\text{in }Q_{[n-H,n]}.
\]
Therefore,
\begin{equation}\label{vn}
\widehat u(n)\leq\max_{x\in\Omega}w(x,n).
\end{equation}

We next estimate $w(x,n)$. Since \(w\) is caloric in \(Q_{[n-H,n]}\) and vanishes on
the lateral boundary, by \eqref{evolutionfull}, we have
\[
w(\cdot,k+1)=Pw(\cdot,k),
\qquad n-H\leq k<n.
\]
Iterating this identity over the \(H\) time steps gives
\[
w(\cdot,n)=P^Hw(\cdot,n-H).
\]
Since \(w(x,n-H)=M\) for every \(x\in\Omega\),
we have
\[
w(\cdot,n-H)=M\mathbf1,
\]
which implies that
\[
w(\cdot,n)=P^H(M\mathbf1)=MP^H\mathbf1.
\]
Hence, by \eqref{survivalfull}, we get that
\[
w(x,n)=M(P^H\mathbf1)(x)
=M\mathbb P_x[\tau_\Omega>H].
\]

For each $x\in\Omega$, choose a shortest admissible path
\[
x=x_0,x_1,\ldots,x_{h(x)}
\]
from $x$ to $\partial\Omega$, so that $x_i\in\Omega$ with $0\leq i<h(x)$
and
\[
x_{h(x)}\in\partial\Omega,
\qquad
x_{i+1}-x_i\in\Gamma,\quad 0\leq i<h(x).
\]
Such a path exists because $\Omega$ is finite and connected by
nearest-neighbor steps, and all unit steps are admissible. By the
definition of $H$,
\[
h(x)\leq H.
\]
By the Markov property and the uniform ellipticity condition,   the probability that the walk follows
this prescribed path is
\[
\begin{aligned}
&\mathbb P_x\big[
S_1=x_1,\ldots,S_{h(x)}=x_{h(x)}
\big]\\
&\qquad=
\prod_{i=0}^{h(x)-1}
\pi(x_i,x_{i+1}-x_i)\\
&\qquad\geq\lambda^{h(x)}\geq\lambda^H
\\&\qquad=\delta.
\end{aligned}
\]
On the event that the walk follows this path, it exits $\Omega$
at step $h(x)\leq H$. Consequently,
\begin{equation*}\label{vv}
\mathbb P_x[\tau_\Omega\leq H]
\geq\delta,
\qquad x\in\Omega.
\end{equation*}
It follows that
\[
\begin{aligned}
w(x,n)
&=M\mathbb P_x[\tau_\Omega>H]\\
&=M\bigl(1-\mathbb P_x[\tau_\Omega\leq H]\bigr)\\
&\leq(1-\delta)M.
\end{aligned}
\]
Taking the maximum over $x\in\Omega$ and using \eqref{vn}, we obtain that
\[
\widehat u(n)\leq(1-\delta)M.
\]
This completes the proof.

\end{proof}

\section{Harnack type inequalities}

Let $D$ be the diameter of the graph induced by $\Omega$, in which
two distinct vertices are adjacent whenever their difference belongs
to $\Gamma\setminus\{0\}$. Let
\[
\ell=\max\{1,D\},\qquad \eta=\lambda^\ell.
\]
By the connectedness of the induced graph, for any $x,y\in\Omega$,
there exists a path in $\Omega$ joining $x$ to $y$ with length at
most $D$. Since $0\in\Gamma$, holding steps are allowed, so the path
can be extended to have exactly $\ell$ steps. The probability of
following this path is bounded from below by $\lambda^\ell$.
Hence,
\begin{equation}\label{fixedkernel}
P^\ell(x,y)\geq\eta>0,\qquad x,y\in\Omega.
\end{equation}
If $\Omega$ consists of a single vertex, then $D=0$ and $\ell=1$,
and the same conclusion follows from the holding probability.

\begin{lm}[Global Harnack estimate on finite cylinders]
\label{jl}
Let $u$ be a nonnegative caloric function on
$Q_{[a,b]}$ with zero lateral boundary data.
Let $T\in\mathbb N$ satisfy
$
a+\ell+T\leq n\leq b-T.
$
Then we have
\[
C_T^{-1}u(0,n)\leq u(x,k)\leq C_Tu(0,n),
\qquad x\in\Omega,\quad n-T\leq k\leq n+T,
\]
where the constant $C_T$ depends only on $\lambda$, $\Gamma$,
$\Omega$ and $T$, and is independent of $u,a,b$ and $n.$
\end{lm}

\begin{proof}
For $a+\ell\leq k\leq b$, write
$u_k=u(\cdot,k).$
By \eqref{evolutionfull}, we get that
\[
u_k=P^\ell u_{k-\ell}.
\]
Using \eqref{fixedkernel} and the fact that the row sums of
$P^\ell$ are at most one, we obtain that
\[
\begin{aligned}
u(x,k)
&=\sum_{z\in\Omega}P^\ell(x,z)u(z,k-\ell)\\
&\geq\eta\sum_{z\in\Omega}u(z,k-\ell),
\end{aligned}
\]
and
\[
\begin{aligned}
u(y,k)
&=\sum_{z\in\Omega}P^\ell(y,z)u(z,k-\ell)\\
&\leq\sum_{z\in\Omega}u(z,k-\ell).
\end{aligned}
\]
Consequently, we get that
\[
u(x,k)\geq\eta u(y,k),
\qquad x,y\in\Omega.
\]
Since $ \widehat u(k)=\max_{x\in\Omega}u(x,k),$
we have that
\begin{equation}\label{finite-sameslice}
\eta\widehat u(k)\leq u(x,k)\leq\widehat u(k),
\qquad x\in\Omega,\quad a+\ell\leq k\leq b.
\end{equation}

We next estimate the variation of $\widehat u(k)$ in time.
Since $u$ is nonnegative and $P$ has nonnegative entries with
row sums at most one, the evolution equation gives, for every
$x\in\Omega$ and $a\leq k<b$,
\[
\begin{aligned}
u(x,k+1)
&=\sum_{y\in\Omega}P(x,y)u(y,k)\\
&\leq\widehat u(k)\sum_{y\in\Omega}P(x,y)\\
&\leq\widehat u(k).
\end{aligned}
\]
Taking the maximum over $x\in\Omega$, we obtain
\[
\widehat u(k+1)\leq\widehat u(k),
\qquad a\leq k<b.
\]

On the other hand, choose $x_k\in\Omega$ such that
\[
u(x_k,k)=\widehat u(k).
\]
Since $0\in\Gamma$ and $\pi(x_k,0)\geq\lambda$, the holding
term gives
\[
\begin{aligned}
\widehat u(k+1)
\geq u(x_k,k+1)
\geq\pi(x_k,0)u(x_k,k)\geq\lambda\widehat u(k),
\end{aligned}
\]
which implies that
\begin{equation}\label{finite-slicechange}
\lambda\widehat u(k)\leq\widehat u(k+1)
\leq\widehat u(k),
\qquad a\leq k<b.
\end{equation}

We now compare $\widehat u(k)$ with $\widehat u(n)$ for
$|k-n|\leq T$. If $k\geq n$, iterating
\eqref{finite-slicechange} yields
\[
\lambda^{k-n}\widehat u(n)
\leq\widehat u(k)\leq\widehat u(n).
\]
Since $k-n\leq T$ and $0<\lambda<1$, we obtain
\[
\lambda^T\widehat u(n)
\leq\widehat u(k)\leq\widehat u(n)\leq \lambda^{-T}\widehat u(n).
\]
If $k\leq n$, monotonicity gives
\[
\widehat u(k)\geq\widehat u(n).
\]
Moreover, iterating the lower bound in
\eqref{finite-slicechange} from time $k$ to time $n$ gives
\[
\widehat u(n)\geq\lambda^{n-k}\widehat u(k).
\]
Hence we derive that
\[
\lambda^{T}\widehat u(n)\leq\widehat u(n)\leq \widehat u(k)\leq\lambda^{-(n-k)}\widehat u(n)
\leq\lambda^{-T}\widehat u(n).
\]
Combining the two cases, we conclude that
\begin{equation}\label{finite-time-comparison}
\lambda^T\widehat u(n)
\leq\widehat u(k)
\leq\lambda^{-T}\widehat u(n),
\quad n-T\leq k\leq n+T.
\end{equation}

The assumptions
\[
a+\ell+T\leq n\leq b-T
\]
and $|k-n|\leq T$ imply that
\[
a+\ell\leq n-T\leq k\leq n+T\leq b.
\]
Hence, \eqref{finite-sameslice} applies at both times $k$ and $n$.
Combining \eqref{finite-sameslice} and
\eqref{finite-time-comparison}, we obtain
\[
\begin{aligned}
u(x,k)\geq\eta\widehat u(k)\geq\eta\lambda^T\widehat u(n)\geq\eta\lambda^T u(0,n),
\end{aligned}
\]
and
\[
\begin{aligned}
u(x,k)\leq\widehat u(k)\leq\lambda^{-T}\widehat u(n)\leq\eta^{-1}\lambda^{-T}u(0,n).
\end{aligned}
\]
Therefore, we get that
\[
C_T^{-1}u(0,n)\leq u(x,k)\leq C_Tu(0,n),
\qquad x\in\Omega,\quad n-T\leq k\leq n+T,
\]
where
$ C_T=(\eta\lambda^T)^{-1}
=\lambda^{-(\ell+T)}$ depends only on $\lambda$, $\Gamma$,
$\Omega$ and $T$, and is independent of $u,a,b$ and $n.$
This completes the proof.
\end{proof}

\begin{crl}[Global Harnack estimate for eternal solutions]
\label{eternal-harnack}
Let $u\in U$. Then, for every $n\in\mathbb Z$ and $T\in \mathbb{N}$,
\[
C_T^{-1}u(0,n)\leq u(x,k)\leq C_Tu(0,n),
\qquad x\in\Omega,\quad n-T\leq k\leq n+T,
\] where the constant $C_T$ depends only on $\lambda$, $\Gamma$, $\Omega$
and $T$, and is independent of $u$. 

\end{crl}

\begin{proof}
Fix $n\in\mathbb Z$ and $T\in\mathbb N$. Since $u\in U$,
its restriction to any finite cylinder is a nonnegative caloric
function with zero lateral boundary data.

Let
$
a=n-T-\ell$ and $b=n+T.$
Then we get that $$a+\ell+T=n=b-T.$$ Thus the hypotheses of Lemma~\ref{jl} are satisfied.
Applying Lemma~\ref{jl} to the restriction of $u$ to
$Q_{[a,b]}$, we obtain
\[
C_T^{-1}u(0,n)\leq u(x,k)\leq C_Tu(0,n),
\qquad x\in\Omega,\quad n-T\leq k\leq n+T.
\]
This proves the corollary.
\end{proof}

\begin{lm}[Global comparison estimate]\label{ct}
Let $u,v\in U$. If $u,v$ satisfy $u(0,1)=v(0,1)$, then there exists a constant
$A\geq1$ depending only on $\lambda,\Gamma,\Omega$ such that
\[
\frac{1}{A}v(x,k)\leq u(x,k)\leq Av(x,k),
\qquad (x,k)\in Q^+ .
\]
\end{lm}

\begin{proof}
Taking $n=1$ and $T=2$ in Corollary~\ref{eternal-harnack}, and setting
$C:=C_2\geq1$, we obtain, for $(x,k)\in\Omega\times[-1,3],$ 
\[
\frac1C u(0,1)\le u(x,k)\le C u(0,1),
\qquad
\frac1C v(0,1)\le v(x,k)\le C v(0,1).
\] Since $u(0,1)=v(0,1)$, we have
\[
u(x,k)\le C u(0,1)
=Cv(0,1)
\le C^2v(x,k),
\]
and
\[
u(x,k)\ge \frac1C u(0,1)
=\frac1C v(0,1)
\ge \frac1{C^2}v(x,k).
\]
Therefore,
\begin{equation}\label{jh}
\frac1{C^2}v(x,k)\le u(x,k)\le C^2v(x,k),
\qquad (x,k)\in\Omega\times[-1,3].
\end{equation}

It remains to extend this estimate to all nonnegative times. Since
\eqref{jh} holds for $0\le k\le3$, we prove by induction that
\[
\frac1{C^2}v(x,k)\le u(x,k)\le C^2v(x,k),
\qquad x\in\Omega,~k\geq 0.
\]

Assume that the above inequality holds at some time $k\ge3$. Using the
evolution formulas
\[
u(\cdot,k+1)=Pu(\cdot,k),
\qquad
v(\cdot,k+1)=Pv(\cdot,k),
\]
and the fact that $P$ is a nonnegative operator, we obtain
\[
u(x,k+1)
\le P(C^2v(\cdot,k))(x)
=C^2v(x,k+1),
\]
and
\[
u(x,k+1)
\ge P\left(\frac1{C^2}v(\cdot,k)\right)(x)
=\frac1{C^2}v(x,k+1).
\]
Thus the same estimate holds at time $k+1$. By induction, it is valid
for every integer $k\ge0$.

Let $A=C^2\geq 1$, then we obtain
\[
\frac1A v(x,k)\le u(x,k)\le Av(x,k),
\qquad (x,k)\in Q^+ .
\]
The constant $A$ depends only on $\lambda,\Gamma$ and $\Omega$.
\end{proof}

\begin{rem}\label{ctc}
The equality condition in Lemma~\ref{ct} can be weakened to a
one-sided inequality. More precisely, if $u,v\in U$ satisfy $u(0,1)\leq v(0,1),$ then
\[
u(x,k)\leq Av(x,k),
\qquad (x,k)\in Q^+.
\]
Indeed, let
\[
\widetilde u=\frac{v(0,1)}{u(0,1)}u.
\]
Then $\widetilde u\in U$ and
$\widetilde u(0,1)=v(0,1)$. By Lemma~\ref{ct},
$\widetilde u\leq Av$ in $Q^+$. Rescaling gives
\[
u\leq A\frac{u(0,1)}{v(0,1)}v\leq Av,
\qquad (x,k)\in Q^+.
\]
\end{rem}

\begin{crl}\label{kk}
Let $u,v\in U$. For any $k_{0}\in\mathbb{Z}$, if $u(0,k_{0})=v(0,k_{0})$, then there exists $A\geq1$ depending only on $\lambda,\Gamma,\Omega$ such that
$$
\frac{1}{A}v(x,k)\leq u(x,k)\leq Av(x,k),
\quad (x,k)\in Q^+_{k_{0}-1}.
$$
\end{crl}

\begin{proof}
Recall that
\[
Q^+_{k_0-1}
=\Omega\times\{k\in\mathbb Z:k\geq k_0-1\}.
\]
Define the time-shifted functions
\[
\widetilde u(x,k)=u(x,k+k_0-1),\qquad
\widetilde v(x,k)=v(x,k+k_0-1),
\qquad (x,k)\in Q.
\]
Since the transition probabilities \(\pi(x,e)\) are independent
of time, \(\widetilde u\) and \(\widetilde v\) belong to \(U\).
Moreover,
\[
\widetilde u(0,1)=u(0,k_0)
=v(0,k_0)=\widetilde v(0,1).
\]
Applying Lemma~\ref{ct} to \(\widetilde u\) and \(\widetilde v\),
we obtain a constant \(A=A(\lambda,\Gamma,\Omega)\geq1\)
such that
\[
\frac1A\widetilde v(x,k)
\leq\widetilde u(x,k)
\leq A\widetilde v(x,k),
\qquad (x,k)\in Q^+.
\]
Substituting the definitions of \(\widetilde u\) and
\(\widetilde v\), we obtain
\[
\frac1A v(x,k+k_0-1)
\leq u(x,k+k_0-1)
\leq A v(x,k+k_0-1),
\qquad x\in\Omega,\quad k\geq0.
\]
Let $k'=k+k_{0}-1$ (so that $k'\ge k_{0}-1$). We obtain that
\[
\frac{1}{A}v(x,k')\leq u(x,k')\leq Av(x,k'),
\quad (x,k')\in Q^{+}_{k_{0}-1}.
\]
This completes the proof.
\end{proof}

\begin{rem}\label{kkc}
If $u,v\in U$ satisfy $u(0,k_0)\leq v(0,k_0)$ for some $k_0\in\mathbb Z$, then
\[
u(x,k)\leq Av(x,k),
\qquad (x,k)\in Q^+_{k_0-1}.
\]
This follows by applying Corollary~\ref{kk} to
$\widetilde u=\frac{v(0,k_0)}{u(0,k_0)}u$ and $v$.
\end{rem}

\begin{lm}\label{oa}
Let $u,v\in U$ satisfy $u(0,0)=v(0,0)$. There exists a constant
$C_*\geq1$, depending only on $\lambda,\Gamma,\Omega$, such that
\[
C_*^{-1}v(x,k)\leq u(x,k)\leq C_*v(x,k),
\qquad (x,k)\in Q.
\]
\end{lm}

\begin{proof}
By Corollary~\ref{kk} with $k_0=0$, the desired comparison holds
for all $k\geq-1$ with constant $A$. It remains to establish a
uniform comparison for the earlier time layers $k<-1$.

Fix an integer $s<-1$ and define
\[
r_s=\frac{u(0,s)}{v(0,s)}>0,
\qquad
\widetilde u_s(x,k)=\frac{u(x,k)}{r_s}.
\]
Then $\widetilde u_s\in U$ and
\[
\widetilde u_s(0,s)=v(0,s).
\]
Applying Corollary \ref{kk} with reference time $s$ and multiplying the
result by $r_s$, we obtain
\begin{equation}\label{pastcomparison}
A^{-1}r_sv(x,k)\leq u(x,k)\leq Ar_sv(x,k),
\qquad k\geq s-1.
\end{equation}

Since $s<-1$, we have $0\geq s-1$, and therefore the above inequalities
can be evaluated at $(0,0)$. Using the assumption $u(0,0)=v(0,0),$
we get $A^{-1}r_s\leq1\leq Ar_s.$
Hence,
\[
A^{-1}\leq r_s\leq A.
\]

Applying these bounds to \eqref{pastcomparison} at time $k=s$ gives
\[
A^{-2}v(x,s)\leq u(x,s)\leq A^2v(x,s),
\qquad x\in\Omega.
\]
Since $s<-1$ was arbitrary, the same estimate holds on every time layer
$k<-1$. Combining this with the comparison already obtained on
$Q^+_{-1}$, we conclude that
\[
A^{-2}v(x,k)\leq u(x,k)\leq A^2v(x,k),
\qquad (x,k)\in Q.
\]
The conclusion follows with $C_*=A^2$.
\end{proof}

\begin{lm}\label{us}
Let $u,v\in U$. Then there exists a constant $C_{*}\geq1$
depending only on $\lambda,\Gamma,\Omega$ such that
\[
\frac{1}{C_*}\frac{u(0,0)}{v(0,0)}v(x,k)
\leq u(x,k)
\leq
C_*\frac{u(0,0)}{v(0,0)}v(x,k),
\qquad (x,k)\in Q.
\]
\end{lm}

\begin{proof}
Set
\[
\tilde{u}(x,k)=\frac{v(0,0)}{u(0,0)}u(x,k).
\]
Since $u\in U$ and $v(0,0)/u(0,0)>0$, we have
$\tilde u\in U$ and
\[
\tilde u(0,0)=v(0,0).
\]
Lemma \ref{oa} yields
\[
\frac1{C_*}v(x,k)\leq \tilde u(x,k)\leq C_*v(x,k).
\]
Using the definition of $\tilde u$ and multiplying by
$u(0,0)/v(0,0)$ gives
\[
\frac1{C_*}\frac{u(0,0)}{v(0,0)}v(x,k)
\leq u(x,k)
\leq
C_*\frac{u(0,0)}{v(0,0)}v(x,k).
\]
\end{proof}

\begin{rem}\label{usc}
If $u,v\in U$ satisfy $u(0,0)\leq v(0,0),$
then Lemma~\ref{us} yields
\[
u(x,k)\leq C_*v(x,k),
\qquad (x,k)\in Q.
\]
\end{rem}

\section{Proofs of main results}

We first establish two elementary estimates that will be used in the
proof of the main results.

\begin{lm}\label{yk}
If $u\in U$, then $\widehat u(k)$ is non-increasing in $\mathbb Z$, and
\[
\lambda\widehat u(k)\leq\widehat u(k+1)\leq\widehat u(k).
\]
\end{lm}

\begin{proof}
For any $x\in\Omega$, the equation gives
\[
u(x,k+1)=\sum_{e\in\Gamma}\pi(x,e)u(x+e,k).
\]
If $x+e\in\Omega$, then
\[
u(x+e,k)\leq\widehat u(k).
\]
If $x+e\in\partial\Omega$, the boundary condition gives
\[
u(x+e,k)=0\leq\widehat u(k).
\]
Hence,
\[
u(x,k+1)\leq
\widehat u(k)\sum_{e\in\Gamma}\pi(x,e)
=\widehat u(k),
\]
and taking the maximum over $x\in\Omega$ yields
\[
\widehat u(k+1)\leq\widehat u(k).
\]

Let $x_k\in\Omega$ satisfy $u(x_k,k)=\widehat u(k).$
Since $0\in\Gamma$, we have
\[
\widehat u(k+1)\geq u(x_k,k+1)
\geq\pi(x_k,0)u(x_k,k)
\geq\lambda\widehat u(k).
\]
Therefore,
\[
\lambda\widehat u(k)\leq\widehat u(k+1)\leq\widehat u(k),
\]
which proves the lemma.
\end{proof}

\begin{lm}[Strong positivity]\label{strongfull}
Let $w$ be a nonnegative eternal caloric function in $Q$ with zero lateral
data. Then either $w\equiv0$ or $w>0$ in $Q$.
\end{lm}

\begin{proof}
Suppose that $w(x_0,k_0)=0$
for some $(x_0,k_0)\in Q$. Apply Lemma~\ref{jl} with $T=0$ to the restriction
of $w$ to $Q_{[k_0-\ell,k_0]}$. We obtain
\[
C_0^{-1}w(0,k_0)\leq w(x,k_0)
\leq C_0w(0,k_0),
\qquad x\in\Omega.
\]
Since $w(x_0,k_0)=0$ and $w\geq0$, the lower bound
implies that
\[
w(0,k_0)=0.
\]
The upper bound then gives
\[
w(x,k_0)=0,\qquad x\in\Omega.
\]

For every $x\in\Omega$, the equation and the holding
probability give
\[
w(x,k+1)\geq\pi(x,0)w(x,k)
\geq\lambda w(x,k).
\]
Hence, if $w(x,k_0)=0$, then
\[
0=w(x,k_0)\geq\lambda w(x,k_0-1),
\]
which implies that $w(x,k_0-1)=0$.
Repeating this argument yields
\[
w(\cdot,k)=0,\qquad k\leq k_0.
\]

For later times, the evolution equation gives
\[
w(\cdot,k+1)=Pw(\cdot,k).
\]
Since $w(\cdot,k_0)=0$, iteration yields
\[
w(\cdot,k)=0,\qquad k\geq k_0.
\]
Consequently, $w\equiv0$ in $Q$.
\end{proof}

\medskip
\noindent{\bf Proof of Theorem \ref{se0}.}

\medskip
\noindent\textbf{Step 1: Existence of a positive eternal solution.} For each positive
integer $N$, let
\[
Q_N=\Omega\times[-N,N].
\]
Define
\[
g(x)=\frac{\operatorname{dist}(x,\partial\Omega)}
{\operatorname{dist}(0,\partial\Omega)},
\qquad x\in\Omega,
\]
where the distance is the Euclidean distance between lattice points.
Then
\[
g(x)>0,\qquad g(0)=1.
\]
Since $\Omega$ is finite,
\[
M_\Omega=\max_{x\in\Omega}g(x)
\]
is finite and independent of $N$.

Consider the problem
\[
\left\{
\begin{aligned}
\mathcal Lu_N(x,k)&=0,
&&x\in\Omega,\quad -N\leq k<N,\\
u_N(x,k)&=0,
&&(x,k)\in\partial_lQ_N,\\
u_N(x,-N)&=g(x),
&&x\in\Omega .
\end{aligned}
\right.
\]
By \eqref{evolutionfull}, the solution is given by
\[
u_N(\cdot,k)=P^{k+N}g,
\qquad -N\leq k\leq N .
\]
Since $P$ has nonnegative entries and row sums at most one,
we have
\[
0\leq P^m\mathbf 1\leq\mathbf 1,
\qquad m\geq0.
\]
Consequently, using $0\leq g\leq M_\Omega\mathbf 1$, we obtain
\[
0\leq u_N(x,k)
=(P^{k+N}g)(x)
\leq M_\Omega(P^{k+N}\mathbf 1)(x)
\leq M_\Omega.
\]
Moreover, since the holding probability satisfies $
\pi(x,0)\geq\lambda,$ we have
\[
P^{k+N}(x,x)\geq\lambda^{k+N}.
\]
Hence, we get that
\[
\begin{aligned}
u_N(x,k)
&=\sum_{y\in\Omega}P^{k+N}(x,y)g(y)\\
&\geq P^{k+N}(x,x)g(x)\\
&\geq \lambda^{k+N}g(x)>0 .
\end{aligned}
\]
Therefore,
\[
u_N(x,k)>0,\qquad x\in\Omega,\quad -N\leq k\leq N .
\]

Normalize at the reference point $(0,0)$ by setting
\[
v_N(x,k)=\frac{u_N(x,k)}{u_N(0,0)} .
\]
Then
\[
v_N(0,0)=1,
\]
and $v_N$ is caloric with zero lateral boundary data.

Fix $T\in\mathbb N$. For $N\geq\ell+T$, apply
Lemma~\ref{jl} to $v_N$ on $Q_{[-N,N]}$ with $n=0$.
Indeed,
\[
-N+\ell+T\leq0\leq N-T.
\]
Since $v_N(0,0)=1$, we obtain
\begin{equation}\label{normalizedfull}
C_T^{-1}\leq v_N(x,k)\leq C_T,
\qquad x\in\Omega,\quad -T\leq k\leq T.
\end{equation}
The constant $C_T$ is independent of $N$.

For every fixed $T$, the set
$\Omega\times[-T,T]$ is finite. By a diagonal argument,
after passing to a subsequence, still denoted by $\{v_N\}$,
there exists a function $v_0:Q\to\mathbb R$ such that
\[
v_N\longrightarrow v_0
\qquad\text{pointwise in }Q
\quad\text{as }N\to+\infty.
\]

Extend $v_0$ by zero on $\partial Q$. Passing to the limit in the
one-step relation gives
\[
v_0(x,k+1)
=
\sum_{e\in\Gamma}\pi(x,e)v_0(x+e,k),
\]
and hence
\[
\mathcal Lv_0=0\quad\text{in }Q .
\]
Moreover,
\[
v_0(0,0)=1 .
\]
For each fixed $(x,k)\in Q$, choose $T\geq |k|$. Passing to the limit in
\eqref{normalizedfull} yields
\[
v_0(x,k)\geq C_T^{-1}>0 .
\]
Therefore $v_0>0$ in $Q$, and $v_0$ has zero lateral boundary data.
Thus,
\[
v_0\in U .
\]

\medskip
\noindent\textbf{Step 2: Classification of positive eternal solutions.} Let
$u,v\in U$ and define
\[
E=\{\mu>0:u(x,k)\leq\mu v(x,k)
\text{ for all }(x,k)\in Q\}.
\]
By Lemma \ref{us},
\[
C_*\frac{u(0,0)}{v(0,0)}\in E .
\]
Hence $E$ is nonempty. Let
\[
K=\inf E .
\]
Since every $\mu\in E$ satisfies
\[
u(0,0)\leq\mu v(0,0),
\]
we have
\[
K\geq\frac{u(0,0)}{v(0,0)}>0 .
\]

Choose $\mu_j\in E$ such that $\mu_j\to K$. Passing to the limit gives
\[
u(x,k)\leq Kv(x,k),
\]
and therefore
\[
w(x,k)=Kv(x,k)-u(x,k)
\]
is a nonnegative eternal caloric function with zero lateral boundary data.

Assume that $w\not\equiv0$. By Lemma \ref{strongfull},
\[
w>0\quad\text{in }Q .
\]
Hence $w\in U$. Applying Lemma \ref{us} to $w$ and $v$ gives
\[
w(x,k)\geq
\varepsilon v(x,k),
\qquad
\varepsilon=
\frac1{C_*}\frac{w(0,0)}{v(0,0)}>0 .
\]
Consequently,
\[
u(x,k)=Kv(x,k)-w(x,k)
\leq(K-\varepsilon)v(x,k).
\]
If $K-\varepsilon\leq0$, this contradicts $u>0$. If
$K-\varepsilon>0$, then $K-\varepsilon\in E$, contradicting the
definition of $K$. Therefore,
\[
w\equiv0,
\]
and
\[
u=Kv .
\]

Taking $v=v_0$, we conclude that every $u\in U$ is a positive
multiple of $v_0$. Since $v_0(0,0)=1$, this representation is unique.
Thus,
\[
U=\{a v_0:a>0\}.
\]
\qed

\
\

\medskip
\noindent{\bf Proof of Theorem \ref{th2}.}

We first prove that there exists $\theta>0$, depending only on
$\lambda,\Gamma,\Omega$, such that
\begin{equation}\label{i2}
\widehat {u}(n-1)\leq(1+\theta)\widehat {u}(n),
\qquad n\in\mathbb Z .
\end{equation}

Indeed, by Corollary~\ref{eternal-harnack} with $T=2$,
there exists a constant $C_2>1$, depending only on
$\lambda,\Gamma,\Omega$, such that
\[
u(x,n-1)\leq C_2u(0,n)
\leq C_2\widehat{u}(n),
\qquad x\in\Omega.
\]
This implies that
\[
\widehat{u}(n-1)\leq C_2\widehat{u}(n).
\]
We obtain \eqref{i2} by taking
$\theta=C_2-1>0$. Then it follows from \eqref{i2} that
\begin{equation}\label{yg}
\widehat {u}(k)\geq(1+\theta)^{-k}\widehat {u}(0)
=\widehat {u}(0)e^{-\alpha k},
\qquad k\geq0,
\end{equation}
and
\begin{equation}\label{yh}
\widehat {u}(k)\leq(1+\theta)^{-k}\widehat {u}(0)
=\widehat {u}(0)e^{\alpha|k|},
\qquad k\leq0,
\end{equation}
where
\[
\alpha=\ln(1+\theta)>0.
\]

Next, we prove the remaining estimates. Let $k\geq0$ and write
\[
k=tH+r,
\qquad t=\left[\frac{k}{H}\right],
\qquad 0\leq r<H .
\]
Then
\[
tH\leq k<(t+1)H .
\]
By Lemma \ref{yk}, $\widehat {u}$ is non-increasing, and hence
\[
\widehat {u}(k)\leq\widehat {u}(tH).
\]
For $t\geq1$, apply Lemma~\ref{lm-01} on the cylinder
$Q_{[(t-1)H,tH]}$ with
\[
n=tH,\qquad M=\widehat{u}((t-1)H).
\]
Since $u\in U$, all the hypotheses of the decay lemma are
satisfied. Hence,
\[
\widehat{u}(tH)
\leq(1-\delta)\widehat{u}((t-1)H).
\]
Iterating this inequality yields
\[\widehat {u}(tH)\leq(1-\delta)^t\widehat {u}(0).\]
For $t=0$, the above estimate is immediate.

Let
\[
\beta=-\frac{\ln(1-\delta)}{H}>0 .
\]
Since $t\geq\frac{k}{H}-1,$ we have
\[
(1-\delta)^t
=e^{-tH\beta}
\leq e^{\beta H}e^{-\beta k}.
\]
Therefore,
\begin{equation}\label{yc}
\widehat {u}(k)\leq \widehat{u}(tH)\leq C\widehat {u}(0)e^{-\beta k},
\qquad k\geq0,
\end{equation}
where
\[
C=e^{\beta H}.
\]

Now let $k\leq0$ and put $m=|k|=-k$. Write
\[
m=tH+r,
\qquad t=\left[\frac{m}{H}\right],
\qquad0\leq r<H .
\]
Then
\[
-(t+1)H<k\leq-tH .
\]
Since $\widehat {u}$ is non-increasing,
\[
\widehat {u}(k)\geq\widehat {u}(-tH).
\]

Applying Lemma~\ref{lm-01} on $Q_{[n-H,n]}$ with
$M=\widehat{u}(n-H)$, we obtain
\[
\widehat{u}(n)\leq(1-\delta)\widehat{u}(n-H),
\]
which means 
\[
\widehat{u}(n-H)\geq
\frac{1}{1-\delta}\widehat{u}(n).
\]
By taking $n=-jH$ for $j=0,\ldots,t-1$ and iterating, we get that
\[
\widehat{u}(-tH)\geq
(1-\delta)^{-t}\widehat{u}(0).
\]
Since 
$t\geq\frac{m}{H}-1,$ we obtain that
\[
(1-\delta)^{-t}
=e^{tH\beta}
\geq e^{-\beta H}e^{\beta m}.
\]
Hence,
\begin{equation}\label{bb}
\widehat {u}(k)\geq\widehat{u}(-tH)\geq
C'\widehat {u}(0)e^{\beta|k|},
\qquad k\leq0,	
\end{equation}
where
\[
C'=e^{-\beta H}.
\]

Combining \eqref{yg}--\eqref{bb}, we complete the proof.
\qed

\
\

\medskip
\noindent{\bf Proof of Theorem~\ref{exactlaw}.}

Let $v_0$ be the normalized generator obtained in Theorem~\ref{se0}.
Since the transition probabilities are independent of time, the time
translation
\[
v_1(x,k)=v_0(x,k+1)
\]
also belongs to $U$. By the classification theorem, there exists a
constant $\rho>0$ such that
\[
v_0(x,k+1)=\rho v_0(x,k),
\qquad (x,k)\in Q.
\]
Because $v_0(0,0)=1$, we get that
\[
\rho=v_0(0,1),
\]

Since $\rho>0$, the above relation can be iterated both forward and
backward in time. Define
\[
\phi(x)=v_0(x,0),\qquad x\in\Omega,
\]
and extend $\phi$ by zero on $\partial\Omega$. Then
\[
\phi(0)=v_0(0,0)=1,
\]
and
\[
v_0(x,k)=\rho^k\phi(x),
\qquad (x,k)\in Q.
\]
In particular, $\phi>0$ in $\Omega$ and $\phi=0$ on
$\partial\Omega$.

Substituting this representation into the caloric equation gives
\[
\rho^{k+1}\phi(x)
=
\sum_{e\in\Gamma}\pi(x,e)\rho^k\phi(x+e).
\]
Dividing by $\rho^k>0$, we obtain
\[
P\phi=\rho\phi.
\]

We next prove that $\rho<1$. By Lemma~\ref{yk},
\[
\lambda\widehat v_0(k)
\leq
\widehat v_0(k+1)
\leq
\widehat v_0(k).
\]
Since
\begin{equation}\label{xc}
\widehat v_0(k+1)=\rho\widehat v_0(k),	
\end{equation}
it follows that
\[
\rho\geq\lambda>0.
\]

On the other hand, applying Lemma~\ref{lm-01} with $n=H$ and
$M=\widehat v_0(0)$ gives
\[
\widehat v_0(H)
\leq
(1-\delta)\widehat v_0(0).
\]
Using the separated form \eqref{xc}, we have
\[
\widehat v_0(H)=\rho^H\widehat v_0(0).
\]
Since $\widehat v_0(0)>0$, it follows that
\[
\rho^H\leq1-\delta<1.
\]
Consequently,
\[
0<\rho\leq(1-\delta)^{1/H}<1.
\]

Under the connectivity and holding assumptions, the killed transition
matrix $P$ is primitive by \eqref{fixedkernel}, since $P^\ell$ has
strictly positive entries. By the Perron--Frobenius theorem, a
strictly positive eigenvector of $P$ corresponds to its spectral
radius. Since
\[
P\phi=\rho\phi
\qquad\text{and}\qquad
\phi>0\quad\text{in }\Omega,
\]
the number $\rho$ is the spectral radius of $P$, and $\phi$ is its
corresponding positive principal eigenfunction \cite{Seneta}.

Finally, by Theorem~\ref{se0}, every $u\in U$ can be written uniquely
as $u=av_0$ for some $a>0$. Hence we get that
\[
u(x,k)=a\rho^k\phi(x).
\]
Since $\widehat{u}(0)=a\max_{x\in\Omega}\phi(x)$, $\rho^k>0$, we derive that
\[
\begin{aligned}
\widehat{u}(k)
&=\max_{x\in\Omega}u(x,k)\\
&=a\rho^k\max_{x\in\Omega}\phi(x)\\
&=\rho^k\widehat{u}(0),
\qquad k\in\mathbb Z.
\end{aligned}
\]

Because $0<\rho<1$,
\[
\widehat u(k)\longrightarrow0
\quad\text{as }k\to+\infty,
\]
whereas
\[
\widehat u(k)\longrightarrow+\infty
\quad\text{as }k\to-\infty.
\]
Since $\widehat u(k)>0$ for every $k\in\mathbb Z$, we conclude that
\[
m(u)=\inf_{k\in\mathbb Z}\widehat u(k)=0.
\]
This completes the proof.
\qed
 
 \
 \

\section{Acknowledgements}
The authors thank the referee for helpful comments and valuable suggestions on this paper.

{ \bf Declaration}
The authors declare that there are no conflicts of interest regarding the publication of this paper.

{ \bf Data availability}
No data were used for the research described in this paper.


\begin{thebibliography}{99}

\bibitem{AS} D. G. Aronson, J. Serrin, Local behavior of solutions of quasilinear parabolic equations. Arch. Rational Mech. Anal. 25 (1967), 81-122.


\bibitem{AC} I. 
Athanasopoulos, L. Caffarelli and S. Salsa, Caloric functions in Lipschitz domains and the regularity of solutions to phase transition problems. Ann. of Math. (2) 143 (1996), no. 3, 413-434.

\bibitem{AP} R. Argiolas, A. Piro Grimaldi, Green's function, caloric measure and Fatou theorem for non-divergence parabolic equations in non cylindrical domains. Forum Math. 20 (2008), no. 2, 213-237.

\bibitem{B1} M. T. Barlow, Random walks and heat kernels on graphs, Cambridge University Press, 2017.


\bibitem{BMS} A. Bouaziz, S. Mustapha and M. Sifi, Discrete harmonic functions on an orthant in $\mathbb{Z}^d$,
Electron. Commun. Probab., 20 (2015), 1-13.


\bibitem{BC} N. Berger, D. Criens, A parabolic Harnack principle for balanced difference equations in random environments. Arch. Ration. Mech. Anal. 245 (2022), no. 2, 899-947.

\bibitem{BR} C. Boutillier, K. Raschel, Martin boundary of killed random walks on isoradial graphs. Potential Anal. 57 (2022), no. 2, 201-226.

\bibitem{CM5} T. Colding,  W. Minicozzi, Optimal bounds for ancient caloric functions. Duke Math. J. 170 (2021), 4171-4182.


\bibitem{DW} D. Denisov, V. Wachtel, Random Walks in Cones, Ann. Probab., 43 (2015), 992-1044.

\bibitem{D} T. Delmotte,
Parabolic Harnack inequality and estimates of Markov chains on graphs. Rev. Mat. Iberoamericana 15 (1999), no. 1, 181-232. 


\bibitem{D1}  E. B. Davies, Heat kernels and spectral theory. Cambridge Tracts in Mathematics, 92. Cambridge University Press, Cambridge, 1989.


\bibitem{D0} J. L. Doob, Discrete potential theory and boundaries, J. Math, and Mech. 8 (1959), 433-458.


\bibitem{D2} E. B. Dynkin, The boundary theory of Markov processes (discrete case), Uspehi Mat. Nauk,
24 (1969), 3-42.


\bibitem{EM} R. Essifi, S. Mustapha,
Upper estimates for inhomogeneous random walks confined to the positive orthant. Electron. Commun. Probab. 26 (2021), Paper No. 49, 14 pp.

\bibitem{FIM} G. Fayolle, R. Iasnogorodski and V. Malyshev, Random walks in the quarter-plane, Springer-Verlag, Berlin, 1999.

\bibitem{G1} A. Grigor'yan, Heat kernel and analysis on manifolds. AMS/IP Studies in Advanced Mathematics, 47. American Mathematical Society, Providence, RI; International Press, Boston, MA, 2009.

\bibitem{GT} X. Guo, H. Tran, Stochastic integrability of heat-kernel bounds for random walks in a balanced random environment. Electron. J. Probab. 29 (2024), Paper No. 194, 31 pp.


\bibitem{HHW} F. Han, B. Hua and L. Wang, Time analyticity of solutions to the heat equation on graphs. Proc. Amer. Math. Soc. 149 (2021), no. 6, 2279-2290.

\bibitem{HW} F. Han, L. Wang, Positive solutions to discrete harmonic functions in unbounded cylinders. J. Korean Math. Soc. 61 (2024), no. 2, 377-393.

\bibitem{H9} P. Ho, Ancient caloric functions on pseudohermitian manifolds. J. Geom. Anal. 33 (2023), no. 2, Paper No. 41, 21 pp.

\bibitem{Ho} P. Horn, A spacial gradient estimate for solutions to the heat equation on graphs. SIAM J. Discrete Math. 33 (2019), no. 2, 958-975.

\bibitem{H1} B. Hua, Ancient caloric functions on graphs with unbounded Laplacians. Int. Math. Res. Not. IMRN (2021), 3056-3077.

\bibitem{H} B. Hua, Dimensional bounds for ancient caloric functions on graphs. Int. Math. Res. Not. IMRN (2022), 4022-4039.

\bibitem{HY} B. Hua, W. Yang, Liouville theorems for ancient solutions of subexponential growth to the heat equation on graphs. Proc. Amer. Math. Soc. 153 (2025), no. 2, 865-877.


\bibitem{KT} H. J. Kuo, N. S. Trudinger, Positive difference operators on general meshes, Duke Math. J.,
83 (1996), 415-433.

\bibitem{L} G. Lawler, Estimates for differences and Harnack inequality for difference operators
coming from random walks with symmetric, spatially inhomogeneous, increments, Proc.
London Math. Soc., 63 (1991), 552-568.

\bibitem{L0} G. Lawler, Random walk and the heat equation, Student Mathematical Library, 55. American Mathematical Society, Providence, RI, 2010.

\bibitem{Lee2025} T. K. Lee, A. Mohandas, Ancient caloric functions and parabolic frequency on graphs. Proc. Amer. Math. Soc. 153 (2025), no. 9, 4053-4069.

\bibitem{LW} Q. Liang, L. Wang, The eternal solutions of parabolic equations with boundary condition. arXiv:2504.00505

\bibitem{MM} I. MacPhee, M. Menshikov and A. Wade, Angular asymptotics for multi-dimensional non-homogeneous random walks with asymptotically zero drift. Markov Process. Related Fields 16 (2010), no. 2, 351-388.

\bibitem{MP} M. Menshikov, S. Popov and A. Wade, Non-homogenous random walks, Lyapunov
function methods for near-critical stochastic systems. Camb. Tracts in Maths. 209, Camb. Univ. Press, (2017).

\bibitem{M} S. Mosconi, Liouville theorems for ancient caloric functions via optimal growth conditions. Proc. Amer. Math. Soc. 149 (2021), no. 2, 897-906.

\bibitem{M1} S. Mustapha, Gaussian estimates for spatially inhomogeneous random walks on $\mathbb{Z}^d$. Ann. Probab. 34 (2006), no. 1, 264-283.

\bibitem{M0} S. Mustapha, Gambler's ruin estimates for random walks with symmetric spatially inhomogeneous increments, Bernoulli, 13 (2007), 131-147.

\bibitem{M2} S. Mustapha, Gaussian estimates for random walks on some unimodular $p$-adic groups. J. Theoret. Probab. 19 (2006), no. 4, 773-787.

\bibitem{MS} S. Mustapha, M. Sifi, Discrete harmonic functions in Lipschitz domains, Electron. Commun. Probab., 24 (2019), 1-15.

\bibitem{WL} L. Wang, Exponential ancient solutions and spectral bands on strip graphs. J. Differential Equations 484 (2026), Paper No. 114737, 30 pp. 

\bibitem{WWZ}L. Wang, L. Wang and C. Zhou, The exponential growth and decay properties for solutions to elliptic equations in unbounded cylinders, J. Korean Math. Soc., 57 (2020), 1573-1590.


\bibitem{WWZ2} L. Wang, L. Wang and C. Zhou, The  exponential growth and decay properties for solutions bounded from below to degenerate elliptic equations in unbounded cylinders, J. Math. Anal. Appl., 516 (2022), 126560.

\bibitem{WZ} L. Wang, Z. Zhang, Gradient estimates for the heat equation on graphs. Comm. Anal. Geom. 27 (2019), no. 4, 965-989.

\bibitem{W} W. Woess, Random walks on infinite graphs and groups. Cambridge University Press, Cambridge, 2000.


\bibitem{Seneta} E. Seneta, Non-negative Matrices and Markov Chains, Springer Series in Statistics, Springer, New York, 2006.

\end{thebibliography}
\end{document}